\documentclass[preprint,12pt]{elsarticle}
\usepackage{fullpage}
\usepackage{hyperref}
\usepackage{amssymb}
\usepackage{amsthm,bm,mathtools}
\usepackage{lineno}
\usepackage{mathrsfs}
\usepackage{amsmath}
\usepackage{color}
\usepackage{arydshln}

\newtheorem{thm}{Theorem}[section]
\newtheorem{lem}[thm]{Lemma}
\newtheorem{coro}[thm]{Corollary}

\newtheorem{conj}[thm]{Conjecture}

\theoremstyle{definition}

\newtheorem{rem}[thm]{Remark}
\numberwithin{equation}{section}

\def\la{\lambda}

\makeatletter

\newcommand{\Rmnum}[1]{\expandafter\@slowromancap\romannumeral #1@}
\makeatother
\allowdisplaybreaks[4]

\journal{Discrete Mathematics}

\begin{document}

\begin{frontmatter}

\title{Preservations of log-convexity on linear transformations}

\author[a]{Yanxin Liu}
\ead{liu-yanxin@outlook.com}

\author[b]{Yanni Pei\corref{cor1}}
\ead{peiyanni@ctgu.edu.cn}
\cortext[cor1]{Corresponding author}

\address[a]{School of Mathematical Sciences, Dalian University of Technology, Dalian 116024, P.R. China}
\address[b]{College of Mathematics and Physics, China Three Gorges University, Yichang 443002, P.R. China}

\begin{abstract}
Many sequences arising in combinatorial enumeration are log-convex, 
and many classical combinatorial triangles have the double preservation of log-convexity property. 
In this paper, 
we present a sufficient criterion for the double preservation of the log-convexity property of triangular arrays. 
As applications, we prove the double preservation of the log-convexity property for every $d$-Hoggatt triangle and give a unified proof of stronger forms of Liu and Wang’s conjecture on the Eulerian triangle and Lin and Zeng’s conjecture on the Jacobi--Stirling triangles of both kinds. 
We also establish the double preservation of the log-convexity property for the Stirling--Whitney--Riordan triangle and its specializations.
\end{abstract}

\begin{keyword}
Log-convexity\sep Linear transformations  \sep Eulerian triangle\sep Jacobi--Stirling triangle
\MSC[2020] 05A20\sep 15B36 \sep 11B37
\end{keyword}

\end{frontmatter}

\section{Introduction}
Let $(x_n)_{n\ge0}$ be a sequence of nonnegative real numbers. 
The sequence is called {\it log-convex} if $x_n^2\le x_{n-1}x_{n+1}$ for $n\ge1.$
Many familiar combinatorial sequences, including the Bell numbers, the Catalan numbers and the Baxter numbers, are log-convex. 
Equivalently, 
for $j\ge i\ge 1$,
$x_ix_j\le x_{i-1}x_{j+1}$,
or all minors of order two of the related Hankel matrix $H(x)=[x_{i+j}]_{i,j\ge 0}$ are nonnegative.
Many methods have been developed to investigate this property,
including recurrence relations and transformations that preserve log-convexity.
We refer the reader to~\cite{CWY11,LW-lcx,Liu11} for more details.

Let $A=[a(n,k)]_{n\ge k\ge0}$ be a triangular array of nonnegative real numbers. Consider the linear transformation
\begin{eqnarray}\label{PLCX}
z_n=\sum_{k=0}^na(n,k)x_k, \quad n=0,1,2,\ldots,
\end{eqnarray}
and 
\begin{eqnarray}\label{DPLCX}
z_n=\sum_{k=0}^na(n,k)x_ky_{n-k}, \quad n=0,1,2,\ldots,
\end{eqnarray}
respectively.
We say the triangle $A$ has the {\it preservation of log-convexity property} (PLCX, for short),
if the linear transformation~\eqref{PLCX} preserves the log-convexity of sequences,
i.e., the  log-convexity of $(x_n)_{n\ge 0}$ implies that of $(z_n)_{n\ge 0}$.
We say the triangle $A$  has the {\it double preservation of log-convexity property} (DPLCX, for short),   
if the log-convexity of $(x_n)_{n\ge 0}$ and $(y_n)_{n\ge 0}$ implies that of the sequence $(z_n)_{n\ge 0}$ in the linear transformation~\eqref{DPLCX}.
Clearly,
the DPLCX property implies the PLCX property.

Wang and Yeh~\cite{WY07} gave some sufficient conditions for transformations of the forms \eqref{PLCX} and \eqref{DPLCX} to preserve log-concavity.
Log-convexity is, in a sense, a more challenging property than log-concavity. 
For example,
even ordinary convolution fails to preserve the property.
Indeed,
constant sequences $x_n=y_n=1$ are log-convex,
whereas their ordinary convolution is $z_n=n+1$,
for which $z_n^2>z_{n-1}z_{n+1}$.
Davenport and P\'olya~\cite{DP49},
however,
proved that the binomial convolution
\begin{eqnarray*}
z_n=\sum_{k=0}^{n}\binom{n}{k}x_ky_{n-k}
\end{eqnarray*}
preserves log-convexity. 
Thus, the Pascal triangle $\left[\binom{n}{k}\right]_{n\ge k\ge 0}$ has the DPLCX property. 
This naturally raises the question of which other combinatorial triangles have this property.

Preservations of log-convexity by linear transformations have been studied for some classical combinatorial triangles.
For example,
Liu and Wang~\cite{LW-lcx} showed that the Pascal triangle and the Stirling triangle of both kinds have the PLCX property.
Liu~\cite{Liu11} obtained further preservation results, including those properties for the Lah triangle and generalized Stirling triangle.
Ahmia and Ram\'irez~\cite{AR23} studied the DPLCX property and obtained some results for several arrays, 
including the Bessel triangle and the Narayana triangle of type B.

In this paper,
we establish a sufficient criterion for the DPLCX property of triangular arrays. 
As applications,
we prove that the $d$-Hoggatt triangle has the DPLCX property and also give a reproof of the DPLCX property for the Narayana triangle of type B.
We also show that several families of recursive arrays, including the Eulerian triangle and the Stirling--Whitney--Riordan triangle, have the DPLCX property.
In particular,
our results provide a unified proof,
in a stronger form,
of Liu and Wang's conjecture~\cite[Conjecture 5.4]{LW-lcx} on the Eulerian triangle and  Lin and Zeng's conjecture~\cite[Conjecture 4.1]{LZ14} on the  Jacobi--Stirling triangles of both kinds.

The paper is organized as follows. 
In Section~\ref{sec:main},
we establish sufficient conditions for the DPLCX property of triangular arrays and present several applications, including stronger results related to conjectures of Liu and Wang and of Lin and Zeng. 
In Section~\ref{sec:SWR},
we prove that the Stirling--Whitney--Riordan triangle has the DPLCX property.
Finally,
in Section~\ref{sec:remark}, we present some concluding remarks.

\section{Main results and applications}
\label{sec:main}
In this section, 
we first establish a sufficient condition for a triangular array to have the DPLCX property. 
\begin{thm}\label{main-result}
Let $A=[a(n,k)]_{n\ge k\ge 0}$ be a triangle of nonnegative numbers, and denote $A_n(q):=\sum^n_{k=0}a(n,k)q^k.$
Suppose for every $n\ge1$,
there exist nonnegative real numbers $u_{n,k}$ and $v_{n,k}$ where $0\le k\le n-1$,
such that 
\begin{eqnarray}\label{eq-A(q)}
A_n(q)=\sum^{n-1}_{k=0}a(n-1,k)(u_{n,k}+v_{n,k}q)q^k.
\end{eqnarray}
Define $R_n(q)=A_{n+1}(q)-\sum^{n-1}_{k=0}a(n-1,k)(u_{n,k}+v_{n,k}q)^2q^k$.
If the polynomial $R_n(q)$ has nonnegative coefficients for all $n\ge 1$,
then the triangle $A$ has the DPLCX property.
\end{thm}
\begin{proof}
Assume that $x=(x_n)_{n\ge 0}$ and $y=(y_n)_{n\ge 0}$ are two log-convex sequences.
Note that $z_n=\sum^n_{k=0}a(n,k)x_{k}y_{n-k}$.
We next show that the sequence $(z_n)_{n\ge 0}$ is log-convex.
Comparing the coefficient of $q^k$ on both sides of~\eqref{eq-A(q)},
\begin{equation*}
a(n,k)=a(n-1,k)u_{n,k}+a(n-1,k-1)v_{n,k-1}.
\end{equation*}
Then by direct computation,
we obtain
\begin{eqnarray}\label{zn+sum}
z_n&=&\sum^n_{k=0}a(n,k)x_ky_{n-k}\nonumber\\
&=&\sum^{n-1}_{j=0}a(n-1,j)u_{n,j}x_jy_{n-j}+\sum^{n-1}_{j=0}a(n-1,j)v_{n,j}x_{j+1}y_{n-j-1}\nonumber\\
&=&\sum^{n-1}_{j=0}a(n-1,j)(u_{n,j}x_jy_{n-j}+v_{n,j}x_{j+1}y_{n-j-1}).
\end{eqnarray}
Since the sequences $x$ and $y$ are log-convex,
we have
\begin{eqnarray}\label{pre-psi}
&&(u_{n,k}x_ky_{n-k}+v_{n,k}x_{k+1}y_{n-1-k})^2 \nonumber\\
&&= u^2_{n,k}x^2_ky^2_{n-k}+2u_{n,k}x_ky_{n-k}v_{n,k}x_{k+1}y_{n-1-k}+v^2_{n,k}x^2_{k+1}y^2_{n-1-k}\nonumber\\
&&\le x_ky_{n-1-k}(u^2_{n,k}x_ky_{n+1-k}+2u_{n,k}v_{n,k}x_{k+1}y_{n-k}+v^2_{n,k}x_{k+2}y_{n-1-k}).
\end{eqnarray}
Denote $\psi(k):=u^2_{n,k}x_ky_{n+1-k}+2u_{n,k}v_{n,k}x_{k+1}y_{n-k}+v^2_{n,k}x_{k+2}y_{n-1-k}$.
Combining~\eqref{zn+sum} and~\eqref{pre-psi},
\begin{equation*}
z^2_n \le \left(\sum^{n-1}_{k=0}a(n-1,k)\sqrt{x_ky_{n-1-k}\psi(k)}\right)^2.
\end{equation*}
Applying the Cauchy-Schwarz inequality,
we get
\begin{eqnarray}\label{zn}
z^2_n     &\le& \left(\sum_{k=0}^{n-1}a(n-1,k)x_ky_{n-1-k}\right)\left(\sum_{k=0}^{n-1}a(n-1,k)\psi(k)\right)\nonumber\\
&=& z_{n-1}\sum^{n-1}_{k=0}a(n-1,k)\psi(k).
\end{eqnarray}
Write $R_n(q)=\sum^{n+1}_{k=0}r_{n,k}q^k$. 
Then by the definition of $R_n(q)$,
\begin{eqnarray}\label{part-R(q)}
\sum^{n-1}_{j=0}a(n-1,j)q^j(u_{n,j}+v_{n,j}q)^2=\sum^{n+1}_{k=0}\left(a(n+1,k)-r_{n,k}\right)q^k.
\end{eqnarray}
Comparing the coefficients of $q^k$ in~\eqref{part-R(q)}, multiplying the resulting identity by $x_k y_{n+1-k}$, and summing over $k=0,1,\dots,n+1$, we obtain
\begin{eqnarray}\label{psi}
\sum^{n-1}_{j=0}a(n-1,j)\psi(j)=\sum^{n+1}_{k=0}\left(a(n+1,k)-r_{n,k}\right)x_ky_{n+1-k}
=z_{n+1}-\sum^{n+1}_{k=0}r_{n,k}x_ky_{n+1-k}.
\end{eqnarray}
Substituting~\eqref{psi} into~\eqref{zn} and rearranging gives
\begin{equation*}
z_{n-1}z_{n+1}\ge z^2_n+z_{n-1}\sum^{n+1}_{k=0}r_{n,k}x_ky_{n+1-k},
\end{equation*}
which implies the log-convexity of $(z_n)_{n\ge 0}$ by the hypothesis of the nonnegativity of $r_{n,k}$.
This completes the proof.
\end{proof}

We now apply Theorem~\ref{main-result} to the $d$-Hoggatt triangles, which include the Pascal, shifted Narayana, and Baxter triangles.
For a positive integer $d$,
the \emph{$d$-Hoggatt triangle} is defined by 
\begin{eqnarray}\label{Hog}
H_d(n,k)=\prod^{d-1}_{i=0}\frac{\binom{n+i}{k}}{\binom{k+i}{k}}
\end{eqnarray}
for $0\le k\le n$.
These numbers enjoy some interesting combinatorial interpretations.
For example,
the number $H_d(n,k)$ counts semistandard tableaux of rectangular shape with $k$ rows and $d$ columns,
with entries in $\{1,\ldots,n\}$ (see~\cite{Cig21} for instance).
The first three members of this family are familiar combinatorial triangles.
Indeed,
\begin{eqnarray*}
H_1(n,k)&=&\binom{n}{k},\nonumber\\
H_2(n,k)&=&\frac{1}{n+1}\binom{n+1}{k}\binom{n+1}{k+1}
\end{eqnarray*}
and 
\begin{eqnarray*}
H_3(n,k)=\frac{2}{(n+1)(n+2)^2}\binom{n+2}{k}\binom{n+2}{k+1}\binom{n+2}{k+2}.
\end{eqnarray*}
Thus, the case of $d=1$ gives the Pascal triangle,
the case of $d=2$ gives the shifted Narayana triangle,
and the case of $d=3$ is the Baxter triangle. 
For $d=1$, the $d$-Hoggatt triangle is DPLCX by the
Davenport--P\'olya theorem~\cite{DP49}.
For general $d$, Chern and Shi~\cite{CS26} and Zeng~\cite{Zen26}
used different methods to show that the $d$-Hoggatt triangle has the PLCX property.
The following result establishes the DPLCX property for all positive integers $d$.
\begin{coro}
For every positive integer $d$,
the $d$-Hoggatt triangle has the DPLCX property.
\end{coro}
\begin{proof}
Let  $u_{n,k}=\prod^{d-1}_{i=1}{(n+i)}/{(n-k+i)}$ and  $v_{n,k}=\prod^{d-1}_{i=1}{(n+i)}/{(k+i+1)}$
for  $n\ge 1$ and $0\le k\le n-1$.
It is clear that $u_{n,k}>0$ and $v_{n,k}>0$.
Following from~\eqref{Hog},
we have
\begin{eqnarray}\label{coe-H(n,k)-1}
u_{n,k}H_d(n-1,k)=\frac{n-k}{n}H_d(n,k), 
\end{eqnarray}
and
\begin{eqnarray}\label{coe-H(n,k)-2}
v_{n,k}H_d(n-1,k)=\frac{k+1}{n}H_d(n,k+1).
\end{eqnarray}
Thus,
the number sequence $H_d(n,k)$ satisfy the following recurrence
\begin{eqnarray*}
H_d(n,k)=u_{n,k}H_d(n-1,k)+v_{n,k-1}H_d(n-1,k-1).
\end{eqnarray*}
Let $H^{(d)}_n(q)=\sum^n_{k=0}H_d(n,k)q^k$ denote the $n$th row-generating polynomial of the $d$-Hoggatt triangle.
Hence, 
\begin{eqnarray*}
H^{(d)}_n(q)=\sum^{n-1}_{k=0}H_d(n-1,k)(u_{n,k}+v_{n,k}q)q^k.
\end{eqnarray*}
We next consider the polynomial $\sum^{n-1}_{k=0}H_d(n-1,k)(u_{n,k}+v_{n,k}q)^2q^k$.
By~\eqref{coe-H(n,k)-1} and~\eqref{coe-H(n,k)-2},
we have 
\begin{eqnarray*}
H_d(n-1,k)u^2_{n,k}&=&\frac{(n-k)(n-k+d)}{n(n+d)}H_d(n+1,k),\nonumber\\
2H_d(n-1,k-1)u_{n,k-1}v_{n,k-1}&=&\frac{2k(n+1-k)}{n(n+d)}H_d(n+1,k),
\end{eqnarray*}
and 
\begin{eqnarray*}
H_d(n-1,k-2)v^2_{n,k-2}&=&\frac{(k-1)(k+d-1)}{n(n+d)}H_d(n+1,k).
\end{eqnarray*}
Note that 
\begin{eqnarray*}
(n-k)(n-k+d)+2k(n+1-k)+(k-1)(k+d-1)=n(n+d)-(d-1),
\end{eqnarray*}
then 
\begin{eqnarray*}
\sum^{n-1}_{k=0}H_d(n-1,k)(u_{n,k}+v_{n,k}q)^2q^k=
1+q^{n+1}+\sum^{n}_{k=1}\left(1-\frac{d-1}{n(n+d)}\right)H_d(n+1,k)q^k.
\end{eqnarray*}
Hence we have 
\begin{eqnarray*}
H^{(d)}_{n+1}(q)-\sum^{n-1}_{k=0}H_d(n-1,k)(u_{n,k}+v_{n,k}q)^2q^k=\frac{d-1}{n(n+d)}\sum^n_{k=1}H_d(n+1,k)q^k,
\end{eqnarray*}
which has nonnegative coefficients.
Therefore,
by Theorem~\ref{main-result},
we obtain that the $d$-Hoggatt triangle has the DPLCX property.
\end{proof}

The~\emph{Narayana polynomials of type B} are defined by
\begin{eqnarray*}
W_n(q)=\sum^n_{k=0}\binom{n}{k}^2q^k.
\end{eqnarray*}
The coefficient matrix of $W_n(q)$ is called the \emph{Narayana triangle of type B}.
Chen, Tang, Wang and Yang~\cite{CTWY10} proved that this matrix has the PLCX property. 
Ahmia and Ram\'irez~\cite{AR23} subsequently established its DPLCX property. 
We now give another proof of this result by using Theorem~\ref{main-result}.
\begin{coro}
The Narayana triangle of type B has the DPLCX property.
\end{coro}
\begin{proof}
For $0\le k\le n-1$,
let $u_{n,k}=n/(n-k)$ and $v_{n,k}=n/(k+1)$.
It is clear that
\begin{eqnarray*}
u_{n,k}\binom{n-1}{k}^2+v_{n,k-1}\binom{n-1}{k-1}^2=\binom{n}{k}^2.
\end{eqnarray*}
Then
\begin{eqnarray*}
W_n(q)=\sum^n_{k=0}\binom{n}{k}^2q^k=\sum^{n-1}_{k=0}\binom{n-1}{k}^2(u_{n,k}+v_{n,k}q)q^k.
\end{eqnarray*}
By direct computation,
we obtain 
\begin{eqnarray*}
\sum^{n-1}_{k=0}\binom{n-1}{k}^2(u_{n,k}+v_{n,k}q)^2q^k&=&\sum^{n-1}_{k=0}\left[\binom{n}{k}+\binom{n}{k+1}q\right]^2q^k \nonumber\\
&=& 1+q^{n+1}+\sum^n_{k=1}\left[\binom{n}{k}+\binom{n}{k-1}\right]^2q^k-q-q^n\nonumber\\
&=&W_{n+1}(q)-q-q^n.
\end{eqnarray*}
Therefore
\begin{eqnarray*}
W_{n+1}(q)-\sum^{n-1}_{k=0}\binom{n-1}{k}^2(u_{n,k}+v_{n,k}q)^2q^k=q+q^n.
\end{eqnarray*}
By Theorem~\ref{main-result}, the Narayana triangle of type B  has the DPLCX property.
\end{proof}
\subsection{Combinatorial triangles with three-term recurrences}
Many famous combinatorial triangles,
including the Eulerian triangle and the Lah triangle, satisfy the following recurrence 
\begin{eqnarray}\label{rr-n+k}
T(n,k)=(a_1n+a_2k+a_3)T(n-1,k)+(b_1n+b_2k+b_3)T(n-1,k-1)
\end{eqnarray}
for $n\ge 1$ and $0\le k \le n$, where $T(n,k)=0$ for $k<0$ or $k> n$.
Liu and Wang~\cite{LW-lcx} studied the $q$-log-convexity of the corresponding row-generating polynomials, and Chen, Wang and Yang~\cite{CWY11} studied their strong $q$-log-convexity.
Liu and Li~\cite{LL16} studied linear transformations associated with~\eqref{rr-n+k} that preserve strong $q$-log-convexity of polynomial sequences. 

We now consider the DPLCX property of arrays satisfying the recurrence~\eqref{rr-n+k}.
The following result provides a sufficient condition for such triangles to be DPLCX.
\begin{thm}\label{linear-coe}
Let $T=[T(n,k)]_{n\ge k\ge 0}$ be a nonnegative triangle satisfying the recurrence~\eqref{rr-n+k}.
If $a_1\ge 0$,
$a_1+a_2\ge 0$,
$b_1\ge 0$ and $b_1+b_2\ge 0$,
then the triangle $T$ has the DPLCX property.
\end{thm}
\begin{proof}
Let $T_n(q)=\sum^n_{k=0}T(n,k)q^k$ denote the $n$-th row-generating function of the triangle $T$.
For $n\ge 1$ and $0\le k\le n-1$,
let $u_{n,k}=a_1n+a_2k+a_3$ and $v_{n,k}=b_1n+b_2(k+1)+b_3$.
By~\eqref{rr-n+k},
we obtain
\begin{eqnarray}\label{rf-T}
T_n(q)=\sum^{n-1}_{k=0}T(n-1,k)(u_{n,k}+v_{n,k}q)q^k.
\end{eqnarray}
Since $a_1+a_3=T(1,0)\ge 0$ and $b_1+b_2+b_3=T(1,1)\ge 0$,
we have 
\begin{eqnarray*}
u_{n,k}=(a_1+a_3)+(n-1-k)a_1+k(a_1+a_2)\ge 0
\end{eqnarray*}
and 
\begin{eqnarray*}
v_{n,k}=(b_1+b_2+b_3)+(n-1-k)b_1+k(b_1+b_2)\ge 0.
\end{eqnarray*}
By Theorem~\ref{main-result},
it remains to show that the polynomial 
\begin{eqnarray*}
R_n(q):=T_{n+1}(q)-\sum^{n-1}_{k=0}T(n-1,k)(u_{n,k}+v_{n,k}q)^2q^k
\end{eqnarray*}
only has nonnegative coefficients. 
Applying the recurrence~\eqref{rr-n+k} to~\eqref{rf-T} gives
\begin{eqnarray*}
T_{n+1}(q)=\sum^{n-1}_{k=0}T(n-1,k)q^k[u_{n,k}u_{n+1,k}+(u_{n,k}v_{n+1,k}+v_{n,k}u_{n+1,k+1})q+v_{n,k}v_{n+1,k+1}q^2].
\end{eqnarray*}
Consequently,
\begin{eqnarray}\label{R+T}
R_n(q)=\sum^{n-1}_{k=0}T(n-1,k)q^k[a_1u_{n,k}+((a_1+a_2)v_{n,k}+b_1u_{n,k})q+(b_1+b_2)v_{n,k}q^2].
\end{eqnarray}
All coefficients on the right-hand side of~\eqref{R+T} are nonnegative under the stated assumptions. 
The conclusion follows from Theorem~\ref{main-result}.
\end{proof}

We now apply Theorem~\ref{linear-coe} to the $r$-colored Eulerian triangle, the Lah triangle, and the shifted coefficient triangle of the Ramanujan polynomials.
We first consider the $r$-colored Eulerian triangle.
For a positive integer $r$, let $\mathfrak{S}_n^{(r)}$
denote the set of $r$-colored permutations of $[n]$.
An \emph{$r$-colored permutation} $w=(\pi,c)$ consists of
a permutation $\pi=\pi_1\cdots\pi_n$ of $[n]$ and a color sequence
$c=(c_1,\ldots,c_n)\in\{0,1,\ldots,r-1\}^n$.
Assume $\pi_{n+1}=n+1$ and $c_{n+1}=0$.
An index $i\in[n]$ is called a \emph{descent} of $w$
if $c_i>c_{i+1}$, or if $c_i=c_{i+1}$ and
$\pi_i>\pi_{i+1}$.
Let $E^{(r)}(n,k)$ denote the number of
$r$-colored permutations with exactly $k$ descents.
The matrix $[E^{(r)}(n,k)]_{n,k\ge 0}$
is called the \emph{$r$-colored Eulerian triangle}.
Steingr\'imsson~\cite{Ste94} showed that these numbers satisfy
the recurrence
\begin{equation}\label{rr-r-E}
E^{(r)}(n,k)
=(rk+1)E^{(r)}(n-1,k)+[r(n-k+1)-1]E^{(r)}(n-1,k-1),
\end{equation}
with $E^{(r)}(0,0)=1$.
When $r=1$ and $r=2$, we recover the classical
Eulerian triangles of types A and B, respectively.
For the classical Eulerian triangle,
Liu and Wang~\cite{LW-lcx} proposed the following conjecture.

\begin{conj}[{\cite[Conjecture 5.4]{LW-lcx}}]
\label{conj-L-W}
The Eulerian triangle of type A has the PLCX property.
\end{conj}
The following result establishes the DPLCX property of the $r$-colored Eulerian triangle,
thereby confirming and strengthening the conjecture of Liu and Wang.

\begin{coro}
For an integer $r\ge 1$,
the $r$-colored Eulerian triangle has the DPLCX property.
\end{coro}
\begin{proof}
Following from the recurrence~\eqref{rr-r-E},
we have $(a_1,a_2,a_3)=(0,r,1)$ and $(b_1,b_2,b_3)=(r,-r,r-1)$.
Note that $a_1=0$, 
$a_1+a_2=r$,
$b_1=r$ and  $b_1+b_2=0$.
Thus the $r$-colored Eulerian matrix has the DPLCX property by Theorem~\ref{linear-coe}.
\end{proof}

\begin{rem}
It is worth mentioning that Gao et al.~\cite{GLW} also independently confirmed
the Conjecture~\ref{conj-L-W} by studying linear transformations
that preserve the strong $q$-log-convexity of polynomial sequences.
\end{rem}

We next consider the Lah triangle.
The unsigned Lah number $L(n,k)$ counts partitions of $[n]$ into $k$ nonempty blocks, with a linear order on each block and no order on the set of blocks.
These numbers satisfy the recurrence
\begin{equation}\label{rr-L}
L(n,k)=(n+k-1)L(n-1,k)+L(n-1,k-1),
\end{equation}
with $L(0,0)=1$ and $L(n,0)=0$ for $n\ge 1$.
The matrix $[L(n,k)]_{n\ge k\ge 0}$
is called the Lah triangle.
Liu~\cite{Liu11} proved that the Lah triangle has the PLCX property. 
We have the following stronger result for the DPLCX property of the Lah triangle.
\begin{coro}
The Lah triangle has the DPLCX property.
\end{coro}
\begin{proof}
Comparing the two recurrence relations~\eqref{rr-n+k} and~\eqref{rr-L}, 
we have  $(a_1,a_2,a_3)=(1,1,-1)$ and $(b_1,b_2,b_3)=(0,0,1)$.
Note that $a_1=1$, 
$a_1+a_2=2$,
$b_1=0$ and  $b_1+b_2=0$.
By Theorem~\ref{linear-coe},
the  Lah triangle $[L(n,k)]_{n\ge k\ge 0}$ has the DPLCX property.
\end{proof}

The Ramanujan polynomials $\mathcal R_n(q)$ which are defined by
\begin{eqnarray*}
\mathcal{R}_{n+1}(q)=n(1+q)\mathcal{R}_{n}(q)+q^2\mathcal{R}'_{n}(q)
\end{eqnarray*}
for $n\ge 1$ with $\mathcal{R}_1(q)=1$.
These polynomials are related to a refinement of Cayley's formula for labeled trees.
Let $\mathcal{R}(n,k)$ count the number of rooted trees on $[n]$ with exactly $k$ improper edges.
Shor~\cite{Sho95} showed that 
\begin{eqnarray*}
\mathcal{R}(n,k)=(n-1)\mathcal{R}(n-1,k)+(n+k-2)\mathcal{R}(n-1,k-1)
\end{eqnarray*}
for $n\ge 2$ and $0\le k\le n-1$  with $\mathcal{R}(1,0)=1$.
Zeng~\cite{Zen99} identified the connection with $\mathcal{R}(n,k)$ and the Ramanujan polynomial,
i.e.,
$\mathcal{R}_n(q)=\sum^{n-1}_{k=0}\mathcal{R}(n,k)q^k$.
Chen, Wang and Yang~\cite{CWY11} proved that $\left(\mathcal{R}_n(q)\right)_{n\ge 1}$ is strongly $q$-log-convex.
Let $R(n,k):=\mathcal{R}(n+1,k)$.
Then 
\begin{eqnarray}\label{rr-R}
R(n,k)=nR(n-1,k)+(n+k-1)R(n-1,k-1)
\end{eqnarray}
with $R(0,0)=1$.
Zhu proved that the coefficient matrix $[R(n,k)]_{n\ge k\ge 0}$ has PLCX property~\cite{Zhu18}. 
We strengthen the conclusion by establishing the DPLCX property of the corresponding triangle.
\begin{coro}
The coefficient matrix $[R(n,k)]_{n\ge k\ge 0}$ of Ramanujan polynomials has the DPLCX property.
\end{coro}
\begin{proof}
Comparing the two recurrences~\eqref{rr-n+k} and~\eqref{rr-R}, 
we have  $(a_1,a_2,a_3)=(1,0,0)$ and $(b_1,b_2,b_3)=(1,1,-1)$.
Note that $a_1=1$, 
$a_1+a_2=1$,
$b_1=1$ and  $b_1+b_2=2$.
By Theorem~\ref{linear-coe},
the triangle $[R(n,k)]_{n\ge k\ge 0}$ has the DPLCX property.
\end{proof}

\begin{rem}
Consider the Bessel polynomials in the normalization
\begin{equation*}
B_n(q)=\sum^n_{k=0}\frac{(n+k)!}{(n-k)!k!}q^k.
\end{equation*}
Let $B_n(q)=\sum^n_{k=0}B(n,k)q^k$.
Their coefficients satisfy the recurrence
\begin{eqnarray}\label{rr-B}
B(n,k)=B(n-1,k)+2(n+k-1)B(n-1,k-1)
\end{eqnarray}
with $B(0,0)=1$ and $B(n,k)=0$ for $n< 0$ or $k< 0$.
Ahmia and Ram\'irez~\cite{AR23} proved the triangle $[B(n,k)]_{n\ge k\ge 0}$ has the DPLCX property.
Since the recurrence~\eqref{rr-B} corresponds to $(a_1,a_2,a_3)=(0,0,1)$ and $(b_1,b_2,b_3)=(2,2,-2)$.
Following from Theorem~\ref{linear-coe},
we also obtain that the triangle $[B(n,k)]_{n\ge k\ge 0}$ has the DPLCX property.
\end{rem}
\subsection{Combinatorial triangles with nondecreasing recurrence coefficients}
In this subsection,
we mainly consider triangular arrays whose recurrence coefficients depend only on the column index. 
This form includes the Jacobi--Stirling triangle of the second kind and the central factorial triangles. 

\begin{thm}\label{gen-Stirling}
Let $(u_k)_{k\ge0}$ and $(v_k)_{k\ge0}$ be nonnegative and nondecreasing sequences of real numbers.
Define $T(0,0)=1$ and
\begin{eqnarray}\label{rr-gen-Stirling}
T(n,k)=u_k T(n-1,k) +v_k T(n-1,k-1)
\end{eqnarray}
for $n\ge1$ and $0\le k \le n$,
where $T(n,k)=0$ for $k<0$ or $k>n$.
Then the triangle $[T(n,k)]_{n\ge k\ge0}$ has the DPLCX property.
\end{thm}
\begin{proof}
Note that all entries $T(n,k)$ are nonnegative. 
Let $T_n(q):=\sum^n_{k=0}T(n,k)q^k$.
Following the recurrence~\eqref{rr-gen-Stirling},
we have 
\begin{eqnarray}\label{rf-Tn}
T_{n+1}(q)=\sum^{n}_{k=0}T(n,k)(u_k+v_{k+1}q)q^k.
\end{eqnarray}
Applying~\eqref{rr-gen-Stirling} again,
we also have
\begin{eqnarray}\label{T-part1}
T_{n+1}(q)=\sum^{n-1}_{j=0}u_{j}T(n-1,j)(u_{j}+v_{j+1}q)q^j+\sum^{n}_{j=1}v_{j}T(n-1,j-1)(u_{j}+v_{j+1}q)q^j.
\end{eqnarray}
Let $j=k+1$,
then 
\begin{eqnarray}\label{T-part2}
\sum^{n}_{j=1}v_{j}T(n-1,j-1)(u_{j}+v_{j+1}q)q^j=\sum^{n-1}_{k=0}v_{k+1}T(n-1,k)(u_{k+1}+v_{k+2}q)q^{k+1}.
\end{eqnarray}
Combined~\eqref{rf-Tn}, \eqref{T-part1} and \eqref{T-part2},
we obtain 
\begin{eqnarray}\label{sum-T}
T_{n+1}(q)&=&\sum^{n-1}_{k=0}T(n-1,k)[u_k(u_k+v_{k+1}q)+v_{k+1}q(u_{k+1}+v_{k+2}q)]q^k\nonumber\\
&=& \sum^{n-1}_{k=0}T(n-1,k)[u^2_k+v_{k+1}(u_k+u_{k+1})q+v_{k+1}v_{k+2}q^2]q^k.
\end{eqnarray}
We next consider the polynomial $R_n(q)=T_{n+1}(q)-\sum^{n-1}_{k=0}T(n-1,k)(u_k+v_{k+1}q)^2q^k$.
By~\eqref{sum-T},
we have 
\begin{align*}
R_n(q)&=\sum^{n-1}_{k=0}T(n-1,k)[v_{k+1}(u_{k+1}-u_k)q+v_{k+1}(v_{k+2}-v_{k+1})q^2]q^k \\
&=\sum^{n-1}_{k=0}T(n-1,k)v_{k+1}[(u_{k+1}-u_k)+(v_{k+2}-v_{k+1})q]q^{k+1}.
\end{align*}
Since $u_{k+1}\ge u_k\ge 0$ and $v_{k+1}\ge v_k\ge 0$,
the polynomial $R_n(q)$ only has nonnegative coefficients.
Hence, the matrix $[T(n,k)]_{n\ge k\ge 0}$ has the DPLCX property by Theorem~\ref{main-result}.
\end{proof}

The central factorial numbers of the second kind, denoted by $t(n,k)$,
are defined in~\cite[p. 213-217]{Rio68} by
\begin{equation*}
x^n=\sum_{k=1}^nt(n,k)\,x\prod^{k-1}_{i=1}\left(x+\frac{k}{2}-i\right).
\end{equation*}
Let $U(n,k)=t(2n,2k)$ denote the central factorial numbers of even indices
and $V(n,k)=4^{n-k}t(2n+1,2k+1)$.
Then we have
\begin{equation*}
U(n,k)=k^2\,U(n-1,k)+U(n-1,k-1)
\end{equation*}
and 
\begin{equation*}
V(n,k)=(2k+1)^2\,V(n-1,k)+V(n-1,k-1)
\end{equation*}
where $U(0,0)=V(0,0)=1$.
The numbers $U(n,k)$ and $V(n,k)$ have many interesting combinatorial properties~(see \cite[A036969]{oeis} for more details).
Moreover,
they play an important role in the proof of an inequality concerning rank and crank moments related to Andrews'spt-function \cite{Gar11}.

Zhu~\cite{Zhu14} proved that both triangles are totally positive and that their row-generating polynomials form strongly $q$-log-convex sequences. 
Subsequently, Zhu~\cite{Zhu18} showed that the linear transformations associated with these two triangles preserve strong $q$-log-convexity, thereby establishing their PLCX property. 
We further establish the DPLCX property for both triangles.
\begin{coro}
Both triangles $[U(n,k)]_{n\ge k\ge 0}$ and $[V(n,k)]_{n\ge k\ge 0}$ have the DPLCX property.
\end{coro}

We next consider the Jacobi--Stirling numbers of both kinds,
which were introduced by Everitt et al.~\cite{EKLWY}
in connection with the integral composite powers of
the Jacobi differential operator
\begin{equation*}
\ell_{\alpha,\beta}[y](t)
=\frac{1}{(1-t)^{\alpha}(1+t)^{\beta}}
\left(-(1-t)^{\alpha+1}(1+t)^{\beta+1}y'(t)\right)',
\end{equation*}
where $\alpha,\beta>-1$.
Setting $z=\alpha+\beta+1>-1$,
the Jacobi--Stirling numbers of the second kind
$JS_{n,k}(z)$ and the (unsigned) Jacobi--Stirling
numbers of the first kind $Jc_{n,k}(z)$
satisfy the recurrence relations
\begin{eqnarray*}
JS_{n,k}(z)=JS_{n-1,k-1}(z)+k(k+z)JS_{n-1,k}(z) 
\end{eqnarray*}
and
\begin{eqnarray}\label{eq:rece_Jc}
Jc_{n,k}(z)=Jc_{n-1,k-1}(z)+(n-1)(n-1+z)Jc_{n-1,k}(z), 
\end{eqnarray}
respectively, with
$JS_{0,0}(z)=Jc_{0,0}(z)=1$ and
$JS_{n,k}(z)=Jc_{n,k}(z)=0$
whenever $k<0$ or $k>n$.
In particular, the case of $z=1$ gives the Legendre--Stirling numbers of both kinds.
The Jacobi--Stirling numbers share many properties with the classical Stirling numbers and have been extensively studied;
see~\cite{AGL11,AEGL13,GZ10,Zhu14} for instance.

The matrices $[JS_{n,k}(z)]_{n\ge k\ge 0}$ and
$[Jc_{n,k}(z)]_{n\ge k\ge 0}$ are called the Jacobi--Stirling triangles of the
second and (unsigned) first kinds, respectively.
Lin and Zeng~\cite{LZ14} proved that the sequence
of row-generating polynomials of the Jacobi--Stirling
triangle of the second kind is strongly
$\{z,q\}$-log-convex.
They further presented the following conjecture.
\begin{conj}
For $z\in\{0,1\}$,
the Jacobi--Stirling triangles of both kinds have the PLCX property.
\end{conj}

Subsequently, Zhu~\cite{Zhu18} proved that both transformations preserve the strong $q$-log-convexity of polynomial sequences for all $z\ge 0$,
thereby confirming the conjecture.
We establish that the Jacobi--Stirling
triangles of both kinds have the DPLCX property for all $z\ge -1$ as follows.

\begin{coro}
For every real $z\ge -1$,
the Jacobi--Stirling triangles of both kinds have the DPLCX property.
\end{coro}

\begin{proof}
We first study the Jacobi--Stirling triangle of the second kind.
Its recurrence is of the form~\eqref{rr-gen-Stirling} with $u_k=k(k+z)$ and $v_k=1$.
For $z\ge -1$, both sequences $(u_k)_{k\ge 0}$ and $(v_k)_{k\ge 0}$ are nonnegative and nondecreasing.
By Theorem~\ref{gen-Stirling}, the Jacobi--Stirling triangle of the second kind has the DPLCX property.

We next consider the Jacobi--Stirling triangle of the first kind.
Let $C_n(q)=\sum_{k=0}^{n}Jc_{n,k}(z)q^k$ denote its $n$-th row-generating polynomial.
The recurrence~\eqref{eq:rece_Jc} gives
\begin{equation*}
C_n(q)
=\bigl(q+(n-1)(n-1+z)\bigr)C_{n-1}(q).
\end{equation*}
For $n\ge 1$ and $0\le k\le n-1$, 
let $u_{n,k}=(n-1)(n-1+z)$ and $v_{n,k}=1$.
It is clear that $u_{n,k},v_{n,k}\ge 0$ for $z\ge -1$.
We then have 
\begin{equation*}
C_n(q)=\sum_{k=0}^{n-1}
Jc_{n-1,k}(z)(u_{n,k}+v_{n,k}q)q^k.
\end{equation*}
We consider the polynomial $R_n(q)=C_{n+1}(q)-\sum_{k=0}^{n-1}Jc_{n-1,k}(z)(u_{n,k}+v_{n,k}q)^2q^k$.
Then
\begin{align*}
R_n(q)
&=C_{n+1}(q)
-\bigl(q+(n-1)(n-1+z)\bigr)^2C_{n-1}(q)\\
&=\bigl[n(n+z)-(n-1)(n-1+z)\bigr]C_n(q)\\
&=(2n+z-1)C_n(q).
\end{align*}
Since $n\ge 1$ and $z\ge -1$, we have
$2n+z-1\ge 0$.
Moreover,
$
C_n(q)=\prod_{j=0}^{n-1}\bigl(q+j(j+z)\bigr)
$
has nonnegative coefficients.
Hence $R_n(q)$ has nonnegative coefficients
for all $n\ge 1$.
It follows from Theorem~\ref{main-result} that the
Jacobi--Stirling triangle of the first kind
also has the DPLCX property,
which completes the proof.
\end{proof}

\section{The Stirling-Whitney-Riordan triangle}
\label{sec:SWR}
In this section, we prove the double PLCX property of the Stirling-Whitney-Riordan triangle.
Zhu~\cite{Zhu21SWR}  introduced the Stirling-Whitney-Riordan triangle $[T(n,k)]_{n\ge k\ge 0}$ as a common generalization of the Stirling triangle of the second kind,
the Whitney triangle of the second kind and the Riordan triangle.
Let $a_1,a_2,b_1,b_2,\la\ge 0$.
Define $T(0,0)=1$ and  
\begin{eqnarray}\label{rr-T}
T(n,k)&=&(b_1k+b_2)T(n-1,k-1)\nonumber\\
&&+[(a_1+2\la b_1)k+a_2+\la(b_1+b_2)]T(n-1,k)\nonumber\\
&&+\la(a_1+\la b_1)(k+1)T(n-1,k+1)
\end{eqnarray}
for $n\ge 1$ and $0\le k\le n$.
Zhu~\cite{Zhu21SWR} established the coefficientwise total positivity of the Stirling--Whitney--Riordan triangle, while Guo and Liu~\cite{GL23} studied its asymptotic properties.

\begin{thm}
Let $\theta\ge0$ and $A=[a(n,k)]_{n\ge k\ge0}$ be a triangle of nonnegative numbers satisfied the hypotheses of Theorem~\ref{main-result}.
If the triangle $B=[b(n,k)]_{n\ge k\ge0}$ satisfied
\begin{equation*}
A_n(q+\theta)=\sum_{k=0}^{n}b(n,k)q^k,
\end{equation*}
Then the triangle $B$ has the DPLCX property.
\end{thm}
\begin{proof}
For brevity,
let $B_n(q):=\sum_{k=0}^{n}b(n,k)q^k$.
Note $A_n(q)=\sum^{n-1}_{j=0}a(n-1,j)(u_{n,j}+v_{n,j}q)q^j$,
then we have 
\begin{eqnarray}
B_n(q)&=&\sum^{n-1}_{j=0}a(n-1,j)[u_{n,j}+v_{n,j}(q+\theta)](q+\theta)^j\nonumber\\
&=&\sum^{n-1}_{j=0}\sum^j_{k=0}a(n-1,j)\binom{j}{k}\theta^{j-k}(u_{n,j}+\theta v_{n,j}+v_{n,j}q)q^k. \label{eq:B_n}
\end{eqnarray}
It is clear that $b(n,k)=\sum^n_{j=k}a(n,j)\binom{j}{k}\theta^{j-k}\ge 0$.
Let $\omega_{j,k}=a(n-1,j)\binom{j}{k}\theta^{j-k}$.  
By~\eqref{eq:B_n}, then we have
\begin{eqnarray*}
B_n(q)=\sum^{n-1}_{j=0}\sum^j_{k=0}\omega_{j,k}(u_{n,j}+\theta v_{n,j}+v_{n,j}q)q^k
\end{eqnarray*}
We next consider the sequence $z_n=\sum_{k=0}^nb(n,k)x_ky_{n-k}$.
Then
\begin{eqnarray*}
z_n=\sum^{n-1}_{j=0}\sum^j_{k=0}\omega_{j,k}((u_{n,j}+\theta v_{n,j})x_ky_{ n-k}+v_{n,j}x_{k+1}y_{n-1-k}).
\end{eqnarray*}
Let $\phi(j,k)=(u_{n,j}+\theta v_{n,j})^2x_ky_{n+1-k}+2(u_{n,j}+\theta v_{n,j})v_{n,j}x_{k+1}y_{n-k}+v^2_{n,j}x_{k+2}y_{n-1-k}$.
Similarly as in Theorem~\ref{main-result},
we have 
\begin{eqnarray}\label{SWR-diff}
z^2_n&\le& \left(\sum^{n-1}_{j=0}\sum^j_{k=0}\omega_{j,k}\sqrt{x_ky_{n-1-k}\phi(j,k)}\right)^2\nonumber\\
&\le & \left(\sum^{n-1}_{j=0}\sum^j_{k=0}\omega_{j,k}x_ky_{n-1-k}\right)\, \left(\sum^{n-1}_{j=0}\sum^j_{k=0}\omega_{j,k}\phi(j,k)\right)\nonumber\\
&= &z_{n-1}\sum^{n-1}_{j=0}\sum^j_{k=0}\omega_{j,k}\phi(j,k).
\end{eqnarray}
On the other hand,
we also have 
\begin{eqnarray}\label{SWR-z}
&&\sum^{n-1}_{j=0}\sum^j_{k=0}\omega_{j,k}\phi(j,k)\nonumber\\
&&=\sum^{n-1}_{j=0}\sum^j_{k=0}\omega_{j,k}[(u_{n,j}+\theta v_{n,j})^2x_ky_{n+1-k}+2(u_{n,j}+\theta v_{n,j})v_{n,j}x_{k+1}y_{n-k}+v^2_{n,j}x_{k+2}y_{n-1-k}]\nonumber\\
&&=\sum^{n+1}_{\ell=0}x_{\ell}y_{n+1-\ell}\sum^{n-1}_{j=0}\left[\omega_{j,\ell}(u_{n,j}+\theta v_{n,j})^2+2\omega_{j,\ell-1}(u_{n,j}+\theta v_{n,j})v_{n,j}+\omega_{j,\ell-2}v^2_{n,j}\right]
\end{eqnarray}
Let $R_n(q+\theta):=\sum^{n+1}_{k=0}r^{(\theta)}(n,k)q^k$.
Since $A$ satisfied the hypotheses of Theorem~\ref{main-result},
we have the polynomial $R_n(q)$ has only nonnegative coefficients.
As $\theta\ge 0$,
the coefficients $r^{(\theta)}(n,k)\ge 0$ for all $n,k$.
\begin{eqnarray}\label{SWR-1}
\sum^{n-1}_{j=0}\sum^j_{k=0}\omega_{j,k}(u_{n,j}+\theta v_{n,j}+v_{n,j}q)^2q^k
=\sum^{n-1}_{j=0}(u_{n,j}+\theta v_{n,j}+v_{n,j}q)^2\sum^j_{k=0}\omega_{j,k}q^k.
\end{eqnarray}
Note that for every fixed $j$,
we have 
\begin{eqnarray}\label{SWR-2}
\sum^j_{k=0}\omega_{j,k}q^k=a(n-1,j)\sum^j_{k=0}\binom{j}{k}\theta^{j-k}q^k=a(n-1,j)(q+\theta)^{j}.
\end{eqnarray}
Combined~\eqref{SWR-1} with~\eqref{SWR-2},
\begin{eqnarray}\label{SWR-b}
\sum^{n-1}_{j=0}\sum^j_{k=0}\omega_{j,k}(u_{n,j}+\theta v_{n,j}+v_{n,j}q)^2q^k
&=&\sum^{n-1}_{j=0}a(n-1,j)(q+\theta)^{j}(u_{n,j}+\theta v_{n,j}+v_{n,j}q)^2\nonumber\\
&=&A_{n+1}(q+\theta)-R_n(q+\theta)\nonumber\\
&=&B_{n+1}(q)-R_n(q+\theta)\nonumber\\
&=&\sum^{n+1}_{\ell=0}(b(n+1,\ell)-r^{(\theta)}(n,\ell))q^{\ell}.
\end{eqnarray}
Substituting~\eqref{SWR-b} in~\eqref{SWR-z},
we have 
\begin{eqnarray}
\sum^{n-1}_{j=0}\sum^j_{k=0}\omega_{j,k}\phi(j,k)&=&\sum^{n+1}_{\ell=0} \left(b(n+1,\ell)-r^{(\theta)}(n,\ell)\right)x_\ell y_{n+1-\ell}\nonumber\\
&=&z_{n+1}-\sum^{n+1}_{\ell=0}r^{(\theta)}(n,\ell)x_{\ell}y_{n+1-\ell}.
\end{eqnarray}
By~\eqref{SWR-diff},
we obtain 
\begin{eqnarray*}
z_{n+1}z_{n-1}-z^2_n\ge z_{n-1}\sum^{n+1}_{\ell=0}r^{(\theta)}(n,\ell)x_{\ell}y_{n+1-\ell}.
\end{eqnarray*}
Therefore, the triangle $B=[b(n,k)]_{n\ge k\ge 0}$ is DPLCX by Theorem~\ref{main-result}.
\end{proof}

We next show that the row-generating polynomials of the Stirling--Whitney--Riordan triangle for $\lambda>0$ can be obtained from those for $\lambda=0$ by shifting the variable.

\begin{lem}\label{T+la}
Let $\hat T_n(q)$ and $T_n(q)$ denote the row-generating function of the Stirling--Whitney--Riordan triangle for the case $\la=0$ and $\la> 0$, respectively.
Then we have 
\begin{eqnarray*}
T_n(q)=\hat T_n(q+\la).
\end{eqnarray*}
\end{lem}
\begin{proof}
From the recurrence~\eqref{rr-T},
we have
\begin{eqnarray}\label{rr-row-gf}
T_n(q)=[a_2+(b_1+b_2)(q+\la)]T_{n-1}(q)+(q+\la)[a_1+b_1(q+\la)]T_{n-1}'(q)
\end{eqnarray}
with $T_0(q)=1$.
Let $\la=0$ in the recurrence~\eqref{rr-row-gf},
then we have
\begin{eqnarray}\label{rr-row-gf-la}
\hat T_n(q)=[a_2+(b_1+b_2)q] \hat T_{n-1}(q) +q(a_1+b_1q)\hat T'_{n-1}(q).
\end{eqnarray}
Combined~\eqref{rr-row-gf} with~\eqref{rr-row-gf-la},
\begin{eqnarray}\label{diff-gf-la}
T_n(q)-\hat T_n(q+\la)&=&[a_2+(b_1+b_2)(q+\lambda)] \Bigl(T_{n-1}(q)-\hat T_{n-1}(q+\lambda)\Bigr)\nonumber\\
&&+(q+\lambda)\bigl[a_1+b_1(q+\lambda)\bigr]\Bigl(T_{n-1}'(q)-\hat T_{n-1}'(q+\lambda)\Bigr).
\end{eqnarray}

We next proceed by induction on $n$.
Note that $T_0(q)= \hat T_0(q+\la)=1$,
then the initial condition holds.
Next we assume $T_{n-1}(q)=\hat T_{n-1}(q+\la)$  for $n-1\ge 1$.
Then $T_{n-1}'(q)=\hat T_{n-1}'(q+\la).$
Substituting it in~\eqref{diff-gf-la},
we obtain that $T_n(q)-\hat T_n(q+\la)=0$,
which completes the proof.
\end{proof}

\begin{thm}
\label{thm:SWR}
The Stirling--Whitney--Riordan triangle has the DPLCX property.
\end{thm}
\begin{proof}
Let $\hat T_n(q)=\sum^n_{k=0}\hat T(n,k)q^k$.
By Lemma~\ref{T+la},
it suffices to show that the matrix $[\hat T(n,k)]_{n\ge k\ge 0}$ is DPLCX.
For $n\ge1$ and $0\le k\le n-1$,
let $u_{n,k}=a_1k+a_2$ and $v_{n,k}=b_1(k+1)+b_2$.

By~\eqref{rr-row-gf-la},
we obtain that 
\begin{eqnarray*}
\hat T_n(q)&=&\sum^n_{k=0}(a_1k+a_2)\hat T(n-1,k)q^k+\sum^n_{k=1}(b_1k+b_2)\hat T(n-1,k-1)q^k\\
&=&\sum^{n-1}_{k=0}\hat T(n-1,k)q^k(u_{n,k}+v_{n,k}q).
\end{eqnarray*}
Follows from~\eqref{rr-row-gf-la} again,
we have
\begin{eqnarray*}
\hat T_{n+1}(q)&=&\sum^{n-1}_{k=0}\hat T(n-1,k)\left[u_{n,k}(u_{n,k}+v_{n,k}q)+v_{n,k}q(u_{n,k}+a_1+(v_{n,k}+b_1)q)\right]q^k\nonumber\\
&=&\sum^{n-1}_{k=0}\hat T(n-1,k)[(u_{n,k}+v_{n,k}q)^2+v_{n,k}(a_1q+b_1q^2)]q^k.
\end{eqnarray*}
Therefore, the polynomial $\hat T_{n+1}(q)-\sum^{n-1}_{k=0}\hat T(n-1,k)(u_{n,k}+v_{n,k}q)^2q^k$ has only nonnegative coefficients.
By Theorem~\ref{main-result},
the matrix $[\hat T(n,k)]_{n\ge k\ge 0}$ is DPLCX. 
This completes the proof.
\end{proof}

The Stirling-Whitney-Riordan triangle includes several famous combinatorial matrices as special cases.
We now give some applications of the preceding theorem by specializing the parameters.

We begin with the $r$-Stirling triangle of the second kind.
Broder~\cite{Bro84} introduced the $r$-Stirling numbers as a generalization of the classical Stirling numbers.
The $r$-Stirling number of the second kind $S_r(n,k)$ counts the partitions of $[n+r]$ into $k+r$ nonempty blocks such that the first $r$ elements lie in distinct blocks. 
Then the sequence $S_r(n,k)$ satisfied the following recurrence
\begin{eqnarray*}
S_r(n,k)=(k+r)S_r(n-1,k)+S_r(n-1,k-1)
\end{eqnarray*}
with $S_r(0,0)$=1.
We call the triangles $S_r=[S_r(n,k)]_{n\ge k\ge 0}$ {\it the $r$-Stirling triangle of the second kind}.
Gyimesi and Nyul~\cite{GN19} proved that this triangle is PLCX.
We have the following stronger result for the $r$-Stirling triangle of the second kind.
\begin{coro}
For every nonnegative integer $r$,
the $r$-Stirling triangle of the second kind has the DPLCX property.
\end{coro}

We next consider the Whitney numbers of the second kind,
which generalize the classical Stirling numbers of the
second kind and describe the rank distributions of
Dowling lattices; see~\cite{Dow73}.
For a positive integer $m$, 
the Whitney numbers of the second kind $W_m(n,k)$ satisfy the recurrence
\begin{eqnarray*}
W_m(n,k)=(mk+1)W_m(n-1,k)+W_m(n-1,k-1)
\end{eqnarray*}
with $W_m(0,0)=1$. 
The array $[W_m(n,k)]_{n\ge k\ge0}$ is called the Whitney triangle of the second kind. 
Liu~\cite{Liu11} proved that the Whitney triangle of the second kind preserves log-convexity. 
Later, Liu and Li~\cite{LL16} showed that it also preserves strong $q$-log-convexity of polynomial sequences. 

\begin{coro}
For all positive integers $m$, 
the Whitney triangle of the second kind has the DPLCX property.
\end{coro}

Finally, we consider the Riordan triangle. This triangle first appeared in a 1977 communication by Riordan~\cite{Rio77}. Aigner~\cite{Aig99} subsequently used it to characterize the Bell numbers. 
Let $r(n,k)$ denote the number of partitions of $[n]$ into nonempty blocks with exactly $k$ marked blocks. 
The resulting lower triangular array $[r(n,k)]_{n\ge k\ge0}$ is called the Riordan triangle. 
Its entries satisfy
\begin{eqnarray*}
r(n,k)=\sum_{j=k}^{n}\binom{j}{k}S(n,j),
\end{eqnarray*}
where $S(n,j)$ is a Stirling number of the second kind. 
In particular, $r(n,0)$ is the $n$-th Bell number.  
Moreover, its entries satisfy the following recurrence
\begin{eqnarray*}
r(n,k)=r(n-1,k-1)+(k+1)r(n-1,k)+(k+1)r(n-1,k+1),
\end{eqnarray*}
with $r(0,0)=1$. 
Thus, Theorem~\ref{thm:SWR} gives the following corollary.

\begin{coro}
The Riordan triangle has the DPLCX property.  
\end{coro}

\section{Concluding remarks}
\label{sec:remark}
We have established a sufficient criterion for the DPLCX property and applied it to several families of combinatorial triangles. 
In particular, 
we have proved the DPLCX property for the $d$-Hoggatt triangles for all positive integers $d$ and given a unified proof of stronger forms of the preservation conjectures of Liu and Wang and of Lin and Zeng. 
We have also established a translation result for arrays satisfying our criterion, 
from which the DPLCX property of the Stirling–Whitney–Riordan triangle and its specializations follows.

A natural direction for further study is to determine the necessary and sufficient conditions for DPLCX within broader classes of recursive arrays. 
It would also be interesting to identify which hypotheses of our criterion can be weakened. 
In particular, the unified DPLCX problem for recursive matrices of the Motzkin and Aigner–Shapiro Catalan types remains unresolved by the present results. 
These families provide concrete cases in which to investigate the scope and limitations of the criterion.

\section*{Acknowledgements}
This work was partially supported by the National Natural Science Foundation of China (No. 12401436) and the Natural Science Foundation of Yichang City (No. A25--3--006).

\end{document}